\documentclass[a4paper,12pt,hyperref]{article}
\usepackage{hyperref}
\usepackage{pifont}
\usepackage{amsmath,amsthm,amssymb,amsfonts}
\usepackage{longtable}
\usepackage{multirow}
\usepackage{leftidx}
\usepackage[noend]{algpseudocode}
\usepackage{algorithmicx,algorithm}
\usepackage{bbm,bm}
\usepackage{latexsym}
\usepackage{mathrsfs}
\usepackage{threeparttable}
\usepackage{tabularx}
\usepackage{booktabs}
\usepackage{multicol,graphics}
\usepackage{subfigure}
\usepackage[dvips]{graphicx}
\usepackage{rotating}
\usepackage{epstopdf}
\usepackage{color}% 支持彩色
\usepackage{epsfig}% eps 图像
\usepackage{epstopdf}
\usepackage[dvips]{graphicx}
\usepackage{multicol,graphics}
\usepackage{epsfig}% eps 图像
\usepackage{color}
\usepackage{subfigure}
\usepackage{indentfirst}
\usepackage{geometry}
\usepackage{caption}
\usepackage{authblk}
\usepackage{lineno}
\usepackage{enumerate,mdwlist}
\usepackage[numbers,sort&compress]{natbib}  % 参考文献引用简明格式，中间有-
\usepackage[utf8]{inputenc}
\usepackage{float}%% 固定表格图形的位置
\usepackage{romannum}

\newtheorem{theorem}{Theorem}[section]
\newtheorem{lemma}[theorem]{Lemma}
\newtheorem{proposition}[theorem]{Proposition}
\newtheorem{corollary}[theorem]{Corollary}
\theoremstyle{definition}
\newtheorem{definition}[theorem]{Definition}
\theoremstyle{remark}

\newcommand{\G}{G}
\newcommand{\A}{\mathcal A}
\newcommand{\ceil}[1]{\left\lceil #1\right\rceil}

\newcommand{\Vset}{\operatorname{V}}

\numberwithin{equation}{section}

\begin{document}
%\linenumbers
%----------------Abstract------------------
\pagenumbering{arabic}

\title{Minimum forcing numbers of rectangle grids}
\author[2]{Qiaoyun Shi\thanks{E-mail: \texttt{qyshi@stu.hit.edu.cn}}}
\author[3]{Heping Zhang\footnote{E-mail: \texttt{zhanghp@lzu.edu.cn.}}}
\author[1]{Qianqian Liu\thanks{The corresponding author. E-mail: \texttt{liuqq2023@imut.edu.cn.}}}
\affil[1]{\small College of Science, Inner Mongolia University of Technology, Hohhot, Inner Mongolia 010010, China}
\affil[2]{\small School of Computer Science and Technology, Harbin Institute of Technology (Shenzhen), Shenzhen 518055, China}
\affil[3]{\small School of Mathematics and Statistics, Lanzhou University, Lanzhou, Gansu 730000, China}
\date{}
\maketitle

\begin{abstract}
Pachter and Kim (1998) obtained the lower bound $n$ and
upper bound $n^2$ for the square grid $P_{2n}\square P_{2n}$. Afshani, Hatami, and
Mahmoodian (2004) proved that this range is gapless, so the minimum forcing number
of $P_{2n}\square P_{2n}$ is $n$. For general rectangle grids, the latter authors
gave only an upper bound. In this article, we prove the corresponding lower bounds, using height
functions associated with an arbitrary perfect matching to reduce the
problem to counting disjoint alternating cycles on nested shells.
The lower bound for rectangle grids of even height follows from a
minimal-counterexample argument, and that for grids of odd height from a
parity refinement of the shell count.
These bounds
coincide with those of Afshani, Hatami, and Mahmoodian, so the minimum
forcing numbers of rectangle grids are determined.

    \vskip 0.1 in
    \noindent {\bf Keywords:} Perfect matching; minimum forcing number; rectangle grid
    \medskip
\end{abstract}
%----------------Abstract end------------------
\section{Introduction}
Let $G$ be a graph with the vertex set $V(G)$ and edge set $E(G)$. A \emph{perfect matching} $M$ of $G$ is an edge subset such that every vertex of $G$ is incident with exactly one edge of $M$, which coincides with a Kekul\'{e} structure in organic chemistry. An even cycle $C$ of $G$ is called \emph{$M$-alternating} if the edges of $C$ appear alternately in and outside $M$.

The notion of the forcing number has its origin in the innate degree of
freedom of a Kekul\'e structure, introduced by Klein and Randi\'c \cite{KR}.
It was later extended from benzenoid systems to arbitrary graphs with perfect matchings by Harary et al. \cite{Harary}.
Let $M$ be a perfect matching of $G$. A subset
$F\subseteq M$ is a \emph{forcing set} of $M$ if $F$ is contained in no other perfect matching of $G$. The smallest cardinality of a forcing set of $M$ is called the \emph{forcing number} of $M$, denoted by $f(G,M)$. The \emph{minimum forcing number} of $G$ is the minimum value of $f(G,M)$ over all perfect matchings $M$ of $G$, denoted by $f(G)$. Adams et al. \cite{AM} proved that finding the smallest forcing set is $\mathcal{N}\mathcal{P}$-complete for bipartite graphs with
maximum degree 3. Using this result, Afshani et al. \cite{AHM} proved that computing the minimum forcing number of a bipartite graph with maximum degree 4 is also $\mathcal{N}\mathcal{P}$-complete.

The \emph{Cartesian product} of two graphs $G$ and $H$, written $G\square H$, is a graph defined on $V(G\square H)=\{(g,h)\mid g\in V(G), h\in V(H)\}$, where two vertices $(g_1,h_1)$ and $(g_2,h_2)$ are adjacent if and only if either $g_1=g_2$ and $h_1h_2\in E(H)$, or $g_1g_2\in E(G)$ and $h_1=h_2$.
For integers $m,n\geq 1$, let $\G_{m,n}=P_m\square P_n$ be the rectangle grid for even $mn$, where $P_m$ is a path on $m$ vertices.

$\G_{m,n}$ is one of the most extensively studied families of graphs in the literature on forcing numbers.
Pachter and Kim~\cite{PK} were the first to study the square grid
$G_{2n,2n}$ systematically and showed that $n\le f(G_{2n,2n},M)\le n^{2}$ holds for every perfect matching $M$.
Subsequently, Afshani et al.~\cite{AHM} proved that this interval is gapless, that is, every integer between $n$ and $n^{2}$ occurs as $f(G_{2n,2n},M)$ for some perfect matching $M$. Consequently, they~\cite{AHM} determined the minimum forcing numbers of the square grids.

\begin{proposition}\cite{AHM}\label{eq:square} For integer $n\geq 1$, $f(\G_{2n,2n})=n$.
\end{proposition}

However, Afshani et al.~\cite{AHM} pointed out that determining the minimum forcing numbers of rectangle grids appears to be much more difficult, and  they obtained an upper bound on the minimum forcing numbers of rectangle grids.
\begin{proposition}\cite{AHM}\label{prop:upper}
For integers $k,q\ge1$,
\begin{align}
 f(\G_{2k,(2k+1)q+r})
 &\le kq+\ceil{\frac{r-1}{2}}
 && where\ \ \ \  0\le r\le2k, \label{eq:upper-even}\\
 f(\G_{2k+1,(2k+2)q+2r})
 &\le kq+r
 &&where \ \ \ \ 0\le r\le k.\label{eq:upper-odd}
\end{align}
\end{proposition}

Zhao  and  Zhang  \cite{Zhaozhang}  obtained  that  the  equalities  in  Proposition \ref{prop:upper} hold for $k=1$ by the forcing  polynomials. For an arbitrary perfect matching $M$, by studying the maximum number of disjoint $M$-alternating cycles, we prove that the equalities in Proposition \ref{prop:upper} hold for all rectangle grids admitting perfect matchings.

\begin{theorem}\label{thm:main}
For every integer $k\ge1$,
\begin{align}
 f(\G_{2k,N})&=\ceil{\frac{k(N-1)}{2k+1}}
 &&\text{if }N\ge2k,\label{eq:main-even}\\
 f(\G_{2k+1,N})&=\ceil{\frac{kN}{2k+2}}
 &&\text{if }N\ge2k+2\text{ is even}.\label{eq:main-odd}
\end{align}
In addition, $f(\G_{1,N})=0$ for even $N\geq 2$.%, and the formulas are symmetric in the two dimensions.
\end{theorem}

Let $M$ be a perfect matching of the rectangle grid. In Section \ref{sec:walks}, we define height functions and some
excursion intervals, hence obtain nested $M$-saturated sets.
In Section \ref{sec:shells}, we obtain a family of disjoint $M$-alternating cycles from successive component shells.
In Section \ref{sec:proof}, we give a complete proof for Theorem \ref{thm:main}.

\section{Height function and nested regions}\label{sec:walks}
In this section, for a fixed perfect matching of the rectangle grid, we define the positive and negative excursion intervals
and use them to define a family of nested matching-saturated regions.

For integers $m,n\ge 1$, write
$V(G_{m,n})=\{(r,j)\mid 1\le r\le m,\ 1\le j\le n\}$, where the rows are
numbered from top to bottom and the columns are numbered from left to right.
Throughout this section, let $M$ be a fixed perfect matching of $G_{2k,w}$,
where $k,w\ge1$. If $(r,j-1)(r,j)\in M$, then we say that $(r,j-1)$ and $(r,j)$ are
\emph{$M$-mates} of each other. Since $M$ is a perfect matching of $G_{2k,w}$, every
vertex has a unique $M$-mate. We call the vertex $(r,j)$ \emph{horizontally matched} if its $M$-mate
lies in column $j-1$ or column $j+1$, and \emph{vertically matched}
otherwise; in the latter case its $M$-mate is $(r-1,j)$ or $(r+1,j)$.

 For $1\le j\le w-1$, let $C_j$ be the edge cut between columns $j$ and
$j+1$, that is,
\[
  C_j=\{(r,j)(r,j+1)\mid 1\le r\le 2k\},
\]
and  put
\[
 S_j=\{r\mid (r,j)(r,j+1)\in M\}
 \quad(1\le j\le w-1),
 \qquad S_0=S_w=\varnothing.
\]
Thus $S_j$ is the set of rows in which $M$ meets $C_j$; the boundary cuts
$C_0$ and $C_w$ are empty.
\begin{figure}[H]
\centering
\includegraphics[scale=0.5]{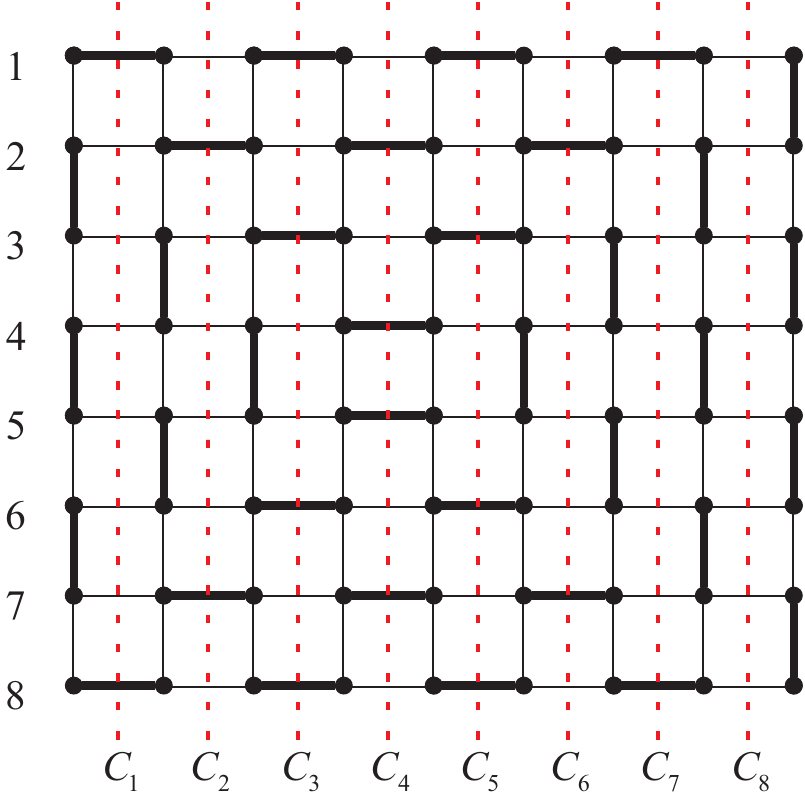}
\caption{\label{figfig1}Rectangle grid $G_{8,9}$, where thick black edges form $M$, and the edges crossing the red dashed vertical lines form the internal edge cuts.}
\end{figure}
Fig.~\ref{figfig1} shows a perfect matching $M$ of $G_{8,9}$ together with the internal edge cuts, where
\[
  \begin{aligned}
    S_1&=\{1,8\}, & S_2&=\{2,7\}, & S_3&=\{1,3,6,8\}, & S_4&=\{2,4,5,7\},\\
    S_5&=\{1,3,6,8\}, & S_6&=\{2,7\}, & S_7&=\{1,8\}, & S_8&=\varnothing .
  \end{aligned}
\]

For $0\le j\le w$ define the \emph{$j$-th height function}
$h_j:\{0,\ldots,2k\}\to\mathbb{Z}$ by
\begin{equation}\label{eq:height}
  h_j(x)=\sum_{\substack{r\in S_j\\ r\le x}}(-1)^{r+1},
  \qquad x\in\{0,\ldots,2k\}.
\end{equation}
Thus $h_j(0)=0$, and $h_0$ and $h_w$ are the two boundary height functions.
Since each row contains at most one edge of $C_j$, the difference
\[
  \Delta_x h_j:=h_j(x)-h_j(x-1)
\]
equals $(-1)^{x+1}$ when $x\in S_j$ and $0$ otherwise. We call
$\Delta_x h_j$ the \emph{step of $h_j$ at row $x$}, and say that this step is
\emph{nonzero} if $\Delta_x h_j\ne 0$.
Thus $h_j$ has a nonzero step exactly at the rows of $S_j$, namely an
\emph{up-step} ($\Delta_x h_j=+1$) at an odd row and a \emph{down-step}
($\Delta_x h_j=-1$) at an even row; at every other row the step is zero.

\begin{lemma}\label{lem:column}
For $1\le j\le w$ and $0\le x\le2k$,
\begin{equation}\label{eq:column}
 S_{j-1}\cap S_j=\varnothing,
 \qquad h_{j-1}(x)+h_j(x)\in\{0,1\}.
\end{equation}
Moreover $h_j(0)=h_j(2k)=0$ for every $j$.
\end{lemma}
\begin{proof}
By the definition of $S_{j-1}$ and $S_j$, a row $r$ lies in $S_{j-1}$
exactly when the $M$-mate of $(r,j)$ is $(r,j-1)$, and in $S_j$ exactly when
its $M$-mate is $(r,j+1)$. Hence the rows of $S_{j-1}\cup S_j$ are precisely
the rows in which the vertex of column $j$ is horizontally matched.
Since every vertex has a unique $M$-mate, $(r,j)$ cannot be matched to both
$(r,j-1)$ and $(r,j+1)$. Hence $S_{j-1}\cap S_j=\varnothing$.

Since $(r,j)$ is horizontally matched exactly when $r\in S_{j-1}\cup S_j$,
we now restrict attention to the vertically matched vertices of column
$j$, i.e., we discard the vertices $(r,j)$ with $r\in S_{j-1}\cup S_j$.
The remaining vertices of column $j$ induce a forest whose components
are paths of even order.
As there are $2k$ rows in total, the rows of
$S_{j-1}\cup S_j$, listed in increasing order, have parities odd, even, odd,
even, \ldots, and the last of them is even.
Consequently, in increasing order the values $(-1)^{r+1}$ over
$S_{j-1}\cup S_j$ alternate as $+1,-1,+1,-1,\ldots$; and all signed prefix sums
are therefore equal to $0$ or $1$, and the total sum is $0$. In particular,
$h_{j-1}(2k)+h_j(2k)=0$. Since $S_0=\varnothing$, we have $h_0(2k)=0$.
Induction on $j$, we yield $h_j(2k)=0$ for all $0\le j\le w$.
\end{proof}

\begin{definition}
For an integer $d\ge1$, a \emph{positive interval of depth $d$},
denoted by $T_d$, at the edge cut $C_j$ $(1\leq j\leq w-1)$ is an interval
$I=(j;[a,b])$, with integers $1\le a<b\le2k$, such that
\[
 h_j(a-1)=h_j(b)=d-1,
 \qquad h_j(x)\ge d\quad(a\le x<b).
\]
A \emph{negative interval of depth $d$}, denoted $R_d$, satisfies
\[
 h_j(a-1)=h_j(b)=-(d-1),
 \qquad h_j(x)\le-d\quad(a\le x<b).
\]
For the perfect matching $M$ of $G_{8,9}$ in Fig. \ref{figfig1}, Fig. \ref{base} shows its height functions.
\begin{figure}[H]
\centering
\includegraphics[scale=0.5]{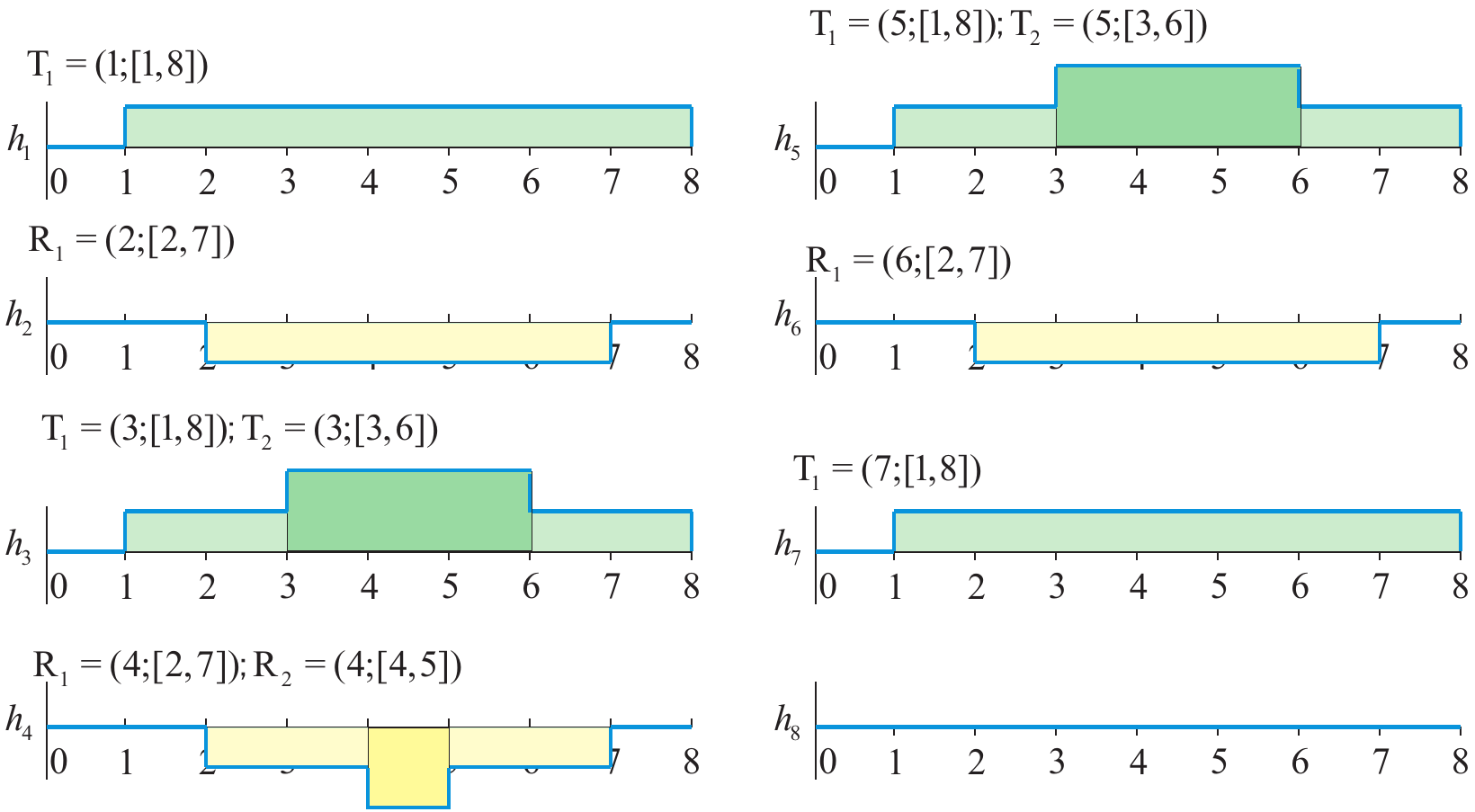}
\caption{\label{base}The height functions $h_1$--$h_8$, where green shading marks the
positive intervals $T_1$ and $T_2$, and yellow shading the negative intervals
$R_1$ and $R_2$.}
\end{figure}

In either definition, the step of $h_j$ at the opening row and at the
closing row is nonzero. Equivalently, a positive (respectively negative)
interval of depth $d$ is a maximal excursion of $h_j$ above (respectively
below) the threshold $d-1$, with the closing row included in the interval.
Set the support of $I$ as
\[
 Q(I)=\{(r,c):a\le r\le b,\ c\in\{j,j+1\}\}.
\]
Thus $Q(I)$ has two columns. A $T_d$ interval starts at an odd row and
ends at an even row; an $R_d$ interval starts at an even row and ends
at an odd row.
\end{definition}

Let $\A_{2d-2}$ be the family of all $T_d$ intervals over all edge cuts $C_j$, $1\le j\le w-1$,
and let $\A_{2d-1}$ be the family of all $R_d$ intervals. Write
\begin{equation}\label{eq:layers}
 n_\ell=|\A_\ell|,
 \qquad U_\ell=\bigcup_{I\in\A_\ell}Q(I).
\end{equation}
Since each $h_j$ is defined on the finite set $\{0,\ldots,2k\}$, its excursions have bounded depth. Thus, $\A_{l}$ is empty for sufficiently large  $l$.
For the perfect matching $M$ of $G_{8,9}$ in Fig. \ref{figfig1}, we obtain
\[
  \begin{aligned}
    \mathcal{A}_0&=\{(j;[1,8])\mid j=1,3,5,7\},
      &\qquad
    \mathcal{A}_1&=\{(j;[2,7])\mid j=2,4,6\},\\[2pt]
    \mathcal{A}_2&=\{(j;[3,6])\mid j=3,5\},
      &\qquad
    \mathcal{A}_3&=\{(4;[4,5])\},
  \end{aligned}
\]
and $\mathcal{A}_\ell=\varnothing$ for all $\ell\ge 4$. Hence
\[
  n_0=4,\qquad n_1=3,\qquad n_2=2,\qquad n_3=1,
  \qquad n_\ell=0\quad\text{for all }\ell\ge 4 .
\]

\begin{lemma}\label{lem:parents} For $I\in\A_\ell$, the sets $Q(I)$ are pairwise disjoint.
Every interval in $\A_{\ell+1}$ has a unique parent in $\A_\ell$ on
each of the two edge cuts adjacent to its own. If $J=(j;[a,b])\in\mathcal{A}_{\ell+1}$ is the child,
write its parents as
\begin{equation}\label{eq:parents}
 p^-(J)=(j-1;[a_-,b_-]),\qquad
 p^+(J)=(j+1;[a_+,b_+]),
 \qquad a_\pm<a<b<b_\pm.
\end{equation}
Thus an $R_d$ child has two $T_d$ parents, and a $T_{d+1} $ child
has two $R_d$ parents. In particular,
$U_{\ell+1}\subseteq U_\ell$.
\end{lemma}
\begin{proof}Without loss of generality, we suppose that $I\in\A_\ell$ is a positive interval of depth $d$.
Let $I'\in\A_\ell$ be another positive interval of depth $d$. Let $I$ be an interval at the edge cut $C_j$
and $I'$ be an interval at the edge set $C_j'$. If $j=j'$,
two distinct excursions of $h_j$ at the same threshold are maximal. Hence their row intervals are disjoint.
If $|j-j'|\ge 2$, then $\{j,j+1\}\cap\{j',j'+1\}=\varnothing$. By the definition, the supports $Q(I)$ and $Q(I')$ are disjoint.

The remaining case is that $|j-j'|=1$. Without loss of generality, we suppose that $j'=j+1$, $I=[a,b]$ and
$I'=[a',b']$, where $1\le j\le w-2$. Since $I$ and $I'$ are positive intervals of depth $d$, both $a$ and $a'$ are odd,
and both $b$ and $b'$ are even. By the contrary that $I$  and $I'$ overlap. Then
$\max(a,a')\le\min(b,b')$. Since $\max(a,a')$ is odd while $\min(b,b')$ is
even, the inequality is in fact strict. Set $x=\max(a,a')$. Then
\[
  a\le x\le b-1,
  \qquad
  a'\le x\le b'-1 ,
\]
whence $h_j(x)\ge d$ and $h_{j+1}(x)\ge d$, contradicting
\eqref{eq:column}.

If $[a,b]$ is a negative interval $R_d$ at $C_j$, then \eqref{eq:column}
gives $h_{j-1}(x),h_{j+1}(x)\ge d$ for all $a\le x<b$. Hence these rows lie
in a single positive interval $T_d$ on each of the neighbouring edge cuts
$C_{j-1}$ and $C_{j+1}$. The opening row of $T_d$ is odd, whereas $a$
is even, and its closing row is even, whereas $b$ is odd; hence the
containment is strict at both ends. Dually, if $[a,b]$ is a positive interval
of depth $d+1$ at $C_j$, then the neighbouring height functions are at most
$-d$ on $[a,b]$, which yields two negative parents $R_d$ with strict
endvertices. Since the two boundary height functions vanish identically, such
children cannot occur at an edge cut lacking a required neighbour. Uniqueness
follows from the disjointness of intervals at a fixed edge cut, and the two
parents together cover the two-column support of the child.
Thus, $U_{\ell+1}\subseteq U_\ell$.
\end{proof}

\begin{figure}[H]
\centering
\includegraphics[scale=0.5]{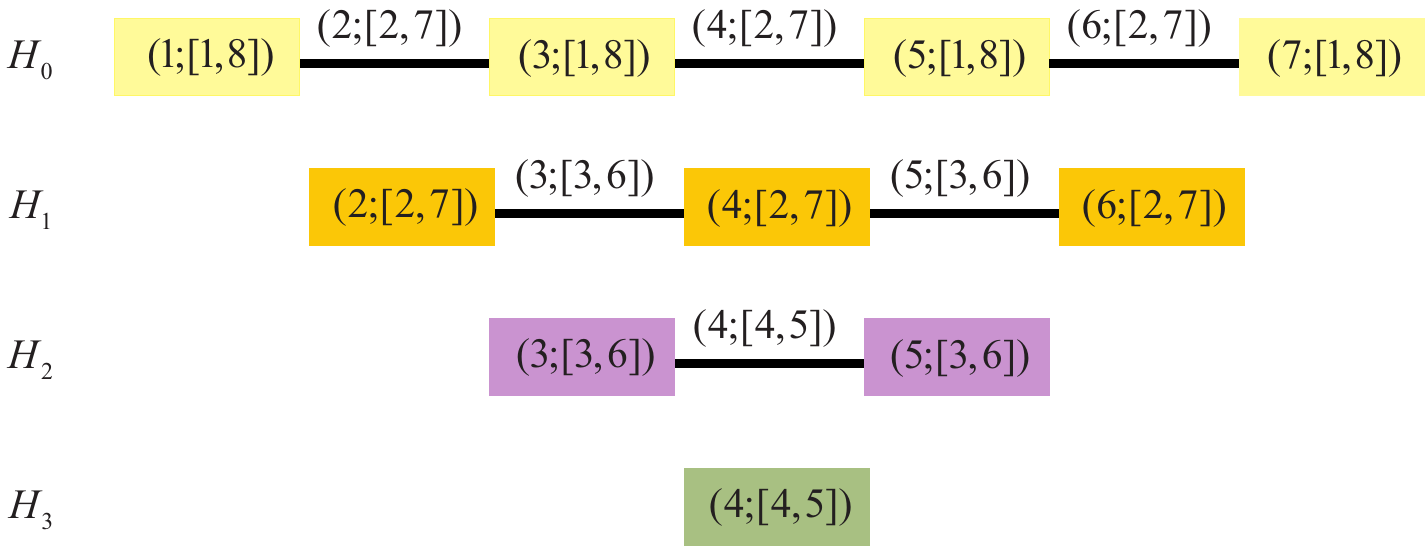}
\caption{\label{multi}The multigraphs $H_0$, $H_1$, $H_2$ and $H_3$.}
\end{figure}

For each $\ell\ge0$, define a multigraph $H_\ell$ whose vertices are
the intervals in $\A_\ell$. Each interval in $\A_{\ell+1}$ is an edge
joining its two parents. Parallel edges are allowed. Let $c_\ell$
be its number of connected components, with isolated vertices included
and with $c_\ell=0$ for the empty graph. For a component $C$ put
\[
 U_{\ell,C}=\bigcup_{I\in\Vset(C)}Q(I).
\]
%The two endvertices of an edge of $H_\ell$ are at edge cuts $C_{j-1}$ and $C_{j+1}$;
%in particular they have the same cut parity.
We will use the elementary
graph inequality
\begin{equation}\label{eq:graph-count}
 n_\ell-n_{\ell+1}\le c_\ell.
\end{equation}
%%%Indeed, every connected component with $v$ vertices has at least $v-1$ edges.
For the perfect matching $M$ of $G_{8,9}$ in Fig. \ref{figfig1}, Fig. \ref{multi} shows the multigraphs $H_0$, $H_1$, $H_2$ and $H_3$. Hence, $c_i=1$ for $0\leq i\leq 3$.

For a vertex  subset $X\subseteq V(G)$, the subgraph \emph{induced by
$X$}, denoted $G[X]$, is the graph with vertex set $X$ in which two vertices
are adjacent if and only if they are adjacent in $G$.
For an edge set $J$ and a vertex set $X$, let $J[X]$ consist of the
edges of $J$ with both endvertices in $X$. Call $X$ \emph{$M$-saturated} if the $M$-mate of every
vertex in $X$ also lies in $X$. Thus $M[X]$ is a perfect matching of
$G[X]$ whenever $X$ is $M$-saturated. Unions, intersections, and
differences of $M$-saturated sets are again $M$-saturated: each such
set is a union of complete pairs of $M$-mates.

\begin{lemma}\label{lem:saturation}
Every $U_{\ell,C}$ is $M$-saturated. Consequently every $U_\ell$ is
$M$-saturated.
\end{lemma}
\begin{proof}

The vertices in the first and last rows of $Q(I)$ are matched across the
edge cut $C_j$ of $I$, by the opening and closing rows that define $I$.
Hence no edge of $M$ leaves $Q(I)$ vertically, and an edge of $M$ crossing
$C_j$ also stays inside $Q(I)$.

It remains to consider an edge of $M$ leaving through a side of $Q(I)$, in
some row $r$, across a neighbouring edge cut $C_i$ with $i=j-1$ or $i=j+1$.
Then $r\notin S_j$, and put $t=h_j(r-1)=h_j(r)$. Since the edge of $M$ crosses
$C_i$ at row $r$, the height function $h_i$ takes a nonzero step there, and
\eqref{eq:column} forces
\begin{equation}\label{eq:side-step}
  \{h_i(r-1),h_i(r)\}=\{-t,1-t\}.
\end{equation}
If $I$ is of type $T_d$, then $t\ge d$, and the step in \eqref{eq:side-step}
belongs to an $R_d$ interval at $C_i$, the row $r$ being included even if it
is the opening or the closing row of that interval. If $I$ is of type $R_d$,
then $t\le -d$, and the step belongs to a $T_{d+1}$ interval at $C_i$.

In either case this is a child $J\in\A_{\ell+1}$. Its parent at $C_j$ is $I$,
since it meets $I$ and parents at a fixed edge cut are disjoint.
Its other parent lies in the same component $C$ of $H_\ell$.
The two parents contain both endvertices of the side edge. Hence the
mate of every vertex of $U_{\ell,C}$ remains in $U_{\ell,C}$,
 and $U_{\ell,C}$ is $M$-saturated.
Combining that $U_\ell=\bigcup_{C}U_{\ell,C}$, where $C$ ranges over all components of
$H_\ell$, we obtain that $U_\ell$ is $M$-saturated.
\end{proof}

\section{Alternating cycles in successive shells}\label{sec:shells}

Define a reference matching $V_\ell$ on $U_\ell$ as follows. When
$\ell$ is even, use vertical edges from every odd row to the next
even row. When $\ell$ is odd, use vertical edges from every even row
to the next odd row. The parities of endvertices of each interval show that
this is a perfect matching on each $Q(I)$, and hence on each
$U_{\ell,C}$. %%%The even-starting convention is used only on $U_\ell$, where these pairs lie inside the relevant intervals.

At each edge cut $C_j$, group the intervals of $\mathcal{A}_{\ell+1}$ into
maximal \emph{clusters of consecutive intervals}: consecutive members
$[a_t,b_t]$ and $[a_{t+1},b_{t+1}]$ satisfy $a_{t+1}=b_t+1$. If a cluster at
$C_j$ has total span $[a,b]$, define its \emph{expanded rectangle} by
\begin{equation}\label{eq:patch}
  B=\{(r,c)\mid a-1\le r\le b+1,\ c\in\{j,j+1\}\}.
\end{equation}
Its two \emph{cap edges} are the edges of $C_j$ in rows $a-1$ and $b+1$.
Since every interval of $\mathcal{A}_{\ell+1}$ with $\ell+1\ge 1$ has a
parent on each side and is strictly contained in it, its total span
$[a,b]$ satisfies $a\ge 2$ and $b\le 2k-1$. Hence the rows $a-1$ and $b+1$
are valid and both cap edges exist.

\begin{lemma}\label{lem:patches}
Every expanded rectangle of a cluster of intervals in
$\mathcal{A}_{\ell+1}$ is contained in a single set $U_{\ell,C}$.
These expanded rectangles are pairwise
disjoint, and each of them is $V_\ell$-saturated. If $W_\ell$ is the union
of all these expanded rectangles, then $U_{\ell+1}\subseteq W_\ell$, and
$W_\ell\setminus U_{\ell+1}$ consists precisely of the endvertices of the
cap edges of these rectangles.
\end{lemma}
\begin{proof}First, we prove that
two immediately consecutive children at a fixed edge cut $C_j$ have the
same parent on each of the two neighbouring edge cuts $C_{j-1}$ and
$C_{j+1}$. To see this, write their intervals as $[a,b]$ and $[b+1,c]$. A
parent of the first ends at a row at least $b+1$, and a parent of the second
starts at a row at most $b$. If these were distinct parents at one edge cut,
their row intervals would overlap, contrary to Lemma~\ref{lem:parents}.
Therefore, the entire cluster has the same two parents.
Since the cluster is strictly contained in each of its two parents, the
parents reach one row beyond the cluster at both ends, that is,
$a^-\le a-1$ and $b^-\ge b+1$. Hence the expanded rectangle is covered by
the union of the supports of its two parents. Since these two parents are
the endvertices of an edge of $H_\ell$, they lie in the same component $C$,
and therefore the expanded rectangle lies in a single set $U_{\ell,C}$.

For two distinct clusters at the same edge cut $C_j$, the difference between the
next starting row and the preceding ending row is an odd integer
greater than one. It is therefore at least three, so expansion by one
row at each end leaves the rectangles disjoint.
Expanded rectangles at neighbouring
edge cuts lie in unions of the disjoint supports of the two parents of the cluster: the parents of a child
at $C_j$ lie at $C_{j-1}$ and $C_{j+1}$, whereas the parents of a child at
$C_{j+1}$ lie at $C_j$ and $C_{j+2}$, and the disjointness of these supports
gives disjointness in this case. Edge cuts at distance at least two are
separated by disjoint pairs of columns.
The parity of the expanded starting and ending rows is the same as that of
the corresponding endpoints of the parents, so the vertical pairs of $V_\ell$
stay inside each expanded rectangle.

Within a cluster the supports of its child intervals cover every row from
$a$ to $b$. Since the expanded rectangles are pairwise disjoint, the only vertices
of a rectangle that lie outside $U_{\ell+1}$ are those in its two rows $a-1$
and $b+1$, that is, the endvertices of its two cap edges. Hence the vertices
of $W_\ell\setminus U_{\ell+1}$ are precisely these endvertices.
\end{proof}

\begin{figure}[htbp]
\centering
\includegraphics[scale=0.5]{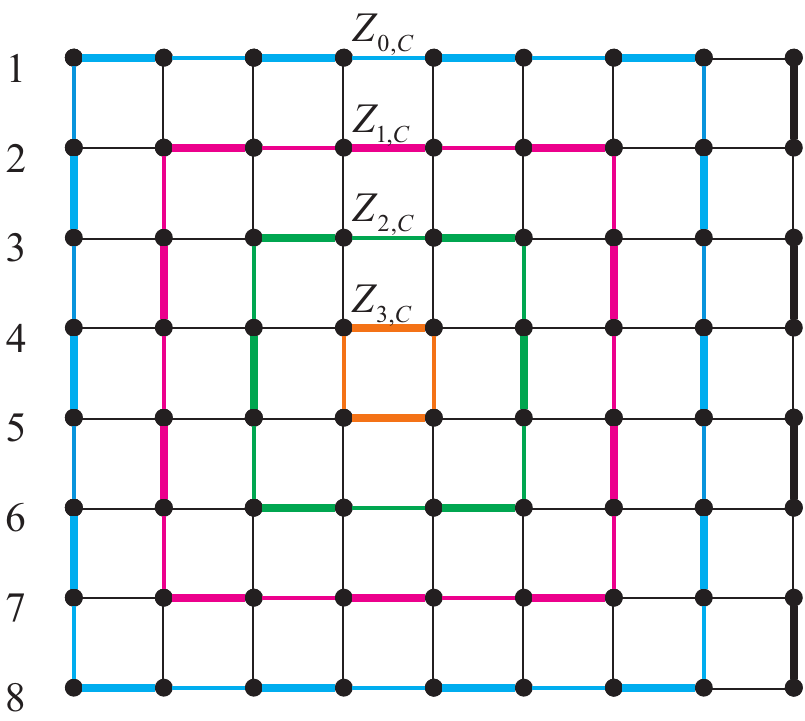}
\caption{\label{cycle}The nested sets and disjoint $M$-alternating cycles.}
\end{figure}

\begin{lemma}\label{lem:shell}
For every component $C$ of $H_\ell$, the component shell $G_{2k,w}[S_{\ell,C}]$ contains an $M$-alternating
cycle $Z_{\ell,C}$, where
$S_{\ell,C}=U_{\ell,C}\setminus U_{\ell+1}$. In particular, $G_{2k,w}[U_\ell\setminus U_{\ell+1}]$ contains
at least $c_\ell$ pairwise vertex-disjoint $M$-alternating cycles.
\end{lemma}
\begin{proof}

By Lemma~\ref{lem:saturation}, $S_{\ell,C}$ is a difference of
$M$-saturated sets and is therefore $M$-saturated. Hence $M[S_{\ell,C}]$
is a perfect  matching of $G_{2k,w}[S_{\ell,C}]$. We construct a second perfect
matching of $G_{2k,w}[S_{\ell,C}]$ directly. Let $\mathcal{K}_{\ell,C}$ be
the set of cap edges of the expanded rectangles contained in $U_{\ell,C}$,
and put
\begin{equation}\label{eq:comparison}
  L_{\ell,C}=V_\ell\bigl[U_{\ell,C}\setminus W_\ell\bigr]
  \ \cup\ \mathcal{K}_{\ell,C}.
\end{equation}
Lemma~\ref{lem:patches} shows that  $V_\ell[U_{\ell,C}\setminus W_\ell]$ is a
perfect matching of $G_{2k,w}[U_{\ell,C}\setminus W_\ell]$, while the cap
edges form a perfect matching of
$G_{2k,w}\bigl[(U_{\ell,C}\cap W_\ell)\setminus U_{\ell+1}\bigr]$. Since
\[
  (U_{\ell,C}\setminus W_\ell)\cup
  \bigl((U_{\ell,C}\cap W_\ell)\setminus U_{\ell+1}\bigr)
  =U_{\ell,C}\setminus U_{\ell+1}=S_{\ell,C},
\]
these two disjoint sets partition $S_{\ell,C}$; hence $L_{\ell,C}$ is a
perfect matching of $G_{2k,w}[S_{\ell,C}]$.

To show that $L_{\ell,C}$ differs from $M[S_{\ell,C}]$, choose an interval
$I=(j;[a,b])$ in $C$ with $1\le j\le w-1$; thus $a$ is its opening row and
$b$ its closing row. Let $e=(a,j)(a,j+1)$ be the horizontal opening edge of
$I$. Since the opening step of $I$ is nonzero, we have $a\in S_j$ and
$e\in M$.

Next we show that neither endvertex of $e$, that is, neither $(a,j)$ nor
$(a,j+1)$, lies in $U_{\ell+1}$. Suppose that some child
$J=(i;[a',b'])\in\mathcal{A}_{\ell+1}$ has one of them in its support
$Q(J)$. If $i=j-1$ or $i=j+1$, then the parent of $J$ at $C_j$ is $I$,
because parents at a fixed edge cut are pairwise disjoint and $Q(J)$ meets
$Q(I)$; strict containment at the top of $I$ then gives $a<a'$, whereas $J$
contains the row $a$, so $a'\le a$, a contradiction. If $i=j$, then $J$
has the opposite sign and cannot contain the opening row of $I$: the two
values of $h_j$ at that step are $d-1$ and $d$ when $I$ is a $T_d$ interval,
and $-(d-1)$ and $-d$ when $I$ is an $R_d$ interval, which is incompatible
with an $R_d$ interval or a $T_{d+1}$ interval, respectively. These are the
only possibilities, since the support of a child $(i;[a',b'])$ lies in
columns $i$ and $i+1$.

We also show that $e$ is not a cap edge. A cap edge equal to $e$ would lie
at the same edge cut $C_j$ as $I$, but the expanded rectangle of its cluster
lies in the supports of its two parents at $C_{j-1}$ and $C_{j+1}$; these
supports belong to intervals in the layer $\mathcal{A}_\ell$, as does
$Q(I)$, and the supports of intervals in a layer are pairwise disjoint, so
they are disjoint from $Q(I)$. This contradicts the fact that both
endvertices of $e$ lie in $Q(I)$.

Finally, every edge of $V_\ell$ is vertical, whereas $e$ is horizontal.
Consequently $e\in M[S_{\ell,C}]\setminus L_{\ell,C}$, so the two perfect
matchings of $G_{2k,w}[S_{\ell,C}]$ are distinct. The symmetric difference
of two distinct perfect matchings decomposes into $M$-alternating cycles.
Choose one and call it $Z_{\ell,C}$, which is a cycle of
$G_{2k,w}[S_{\ell,C}]$.

For a cycle $Z$, we write $V(Z)$ for its vertex set.
Since $V(Z_{\ell,C})\subseteq U_{\ell,C}\subseteq U_\ell$ and
$V(Z_{\ell,C})\cap U_{\ell+1}=\varnothing$, every $Z_{\ell,C}$ is a cycle of
$G_{2k,w}[U_\ell\setminus U_{\ell+1}]$. The sets $U_{\ell,C}$ for distinct
components $C$ are pairwise disjoint, so the cycles $Z_{\ell,C}$ are
pairwise vertex-disjoint. As there are $c_\ell$ components,
$G_{2k,w}[U_\ell\setminus U_{\ell+1}]$ contains at least $c_\ell$ pairwise
vertex-disjoint $M$-alternating cycles.
\end{proof}
For the perfect matching $M$ of $G_{8,9}$ in Fig. \ref{figfig1}, Fig. \ref{cycle} shows the nested sets and disjoint $M$-alternating cycles, where $Z_{0,C}$, $Z_{1,C}$, $Z_{2,C}$ and $Z_{3,C}$ are drawn in blue, red, green and orange, respectively.

\begin{corollary}\label{cor:certificate}
For every $\ell\ge 0$ and every component $C$ of $H_\ell$, there is an
$M$-alternating cycle $Z_{\ell,C}$ contained in the component shell
$S_{\ell,C}$, and the cycles $Z_{\ell,C}$ are pairwise disjoint. In
particular,
\begin{equation}\label{eq:certificate}
  c(M)\ \ge\ \sum_{\ell\ge 0}c_\ell\ \ge\ \sum_{\ell\ge 0}(n_\ell-n_{\ell+1})
  \ =\ n_0 .
\end{equation}
\end{corollary}
\begin{proof}
Since $U_0\supseteq U_1\supseteq\cdots$, the shells $U_\ell\setminus U_{\ell+1}$
are pairwise disjoint: each shell of layer $\ell$ avoids $U_{\ell+1}$, while
every later shell lies inside $U_{\ell+1}$. Hence the cycles $Z_{\ell,C}$
chosen in Lemma~\ref{lem:shell} are pairwise disjoint over all
layers and can be combined into a single family. Applying
\eqref{eq:graph-count} to each layer and telescoping the finite sum gives
the inequality of Corollary~\ref{cor:certificate}. Note that $U_0$ need not
cover all vertices of the grid.
\end{proof}

An \emph{empty} edge cut $C_j$ is one with $S_j=\varnothing$. A matching on a
rectangle grid has \emph{no empty internal edge cut} if every edge cut
strictly inside that rectangle grid is nonempty.

\begin{lemma}\label{lem:even-block}
Suppose $w\ge2$, and let $M$ be a perfect matching of $G_{2k,w}$ that has
no empty internal edge cut. Then
\[
 c(M)\ge\ceil{\frac w2}.
\]
\end{lemma}
\begin{proof}
Mark an internal edge cut if it contains a $T_1$ interval. Since $h_0\equiv 0$ and
$h_0(x)+h_1(x)\in\{0,1\}$ by \eqref{eq:column}, the height function $h_1$
takes values in $\{0,1\}$, and likewise $h_{w-1}$. Hence, both of $h_1$
and  $h_{w-1}$ are nonconstant  because these cuts are nonempty, and
the first and last internal edge cuts $C_1$ and $C_{w-1}$ are marked.
An unmarked internal edge cut $C_j$ has a
nonconstant height function with no positive interval, and hence contains an
$R_1$ interval. By Lemma~\ref{lem:parents}, its two neighbouring edge cuts
$C_{j-1}$ and $C_{j+1}$ are marked. Thus unmarked edge cuts are pairwise
nonadjacent. Therefore at least
$\lceil w/2\rceil$ of the $w-1$ internal edge cuts are marked. Each marked edge
cut contributes at least one interval to $\mathcal{A}_0$, and
Corollary~\ref{cor:certificate} gives the claim.
\end{proof}

\section{Proof of Theorem \ref{thm:main}}\label{sec:proof}

In this section we give a complete proof of Theorem~\ref{thm:main}.
Before proceeding, we state two lemmas. Let $c(M)$ be the maximum number of pairwise disjoint
$M$-alternating cycles in $G$. Pachter and Kim \cite{PK} obtained the following minmax result.

\begin{lemma}\cite{PK}\label{lem:cycles}
Let $M$ be a perfect matching of $G$. Then $f(G,M)\ge c(M)$.
\end{lemma}

\begin{lemma}\label{lem:restriction}
Let $X_1,\ldots,X_t$ be pairwise disjoint $M$-saturated vertex sets of $G$.
Then
\[
 f(G,M)\ge\sum_{i=1}^{t} f(G[X_i],M[X_i]).
\]
\end{lemma}
\begin{proof}
If $F$ is a minimum forcing set of $M$, then $F\cap M[X_i]$
is a forcing set of $M[X_i]$ in $G[X_i]$, and $|F\cap M[X_i]|\geq f(G[X_i],M[X_i])$.
Otherwise a different perfect matching inside $X_i$ could replace
$M[X_i]$, while retaining $M$ outside $X_i$ and all edges of $F$.
Summing over the disjoint parts, we prove the lemma.
\end{proof}

\subsection{The lower bound for even height}\label{sec:even}

For each $k\ge1$, put
\[
 \alpha_k=\frac{k}{2k+1},\qquad
 a_k(n)=\ceil{\alpha_k(n-1)}\quad(n\ge1).
\]

\begin{lemma}\label{lem:ceiling}
For every $k\ge1$ and positive integers $u$ and $v$, we have
\[
 \max\{a_k(u)+a_k(v+1),\ a_k(u+1)+a_k(v)\}
 \ge a_k(u+v+1).
\]
\end{lemma}
\begin{proof}
Write  $A=a_k(u)$, $B=a_k(v)$, and
\[
 x=A-\alpha_k(u-1),\qquad y=B-\alpha_k(v-1),
 \qquad 0\le x,y<1.
\]
Then
\[
  \begin{aligned}
  a_k(u+v+1)&=\ceil{\alpha_k(u+v)}=\ceil{\alpha_k(u-1)+\alpha_k(v-1)+2\alpha_k}\\
 &=\ceil{A-x+B-y+2\alpha_k}= A+B+\ceil{2\alpha_k-x-y}.
 \end{aligned}
 \]

If $x\ge\alpha_k$ and $y\ge\alpha_k$, then
        $2\alpha_k-x-y\le 0$, so  $A+B+\ceil{2\alpha_k-x-y}\leq A+B$. In this case, $\alpha_k-x\geq \frac{k}{2k+1}-1>-1$, and $\ceil{\alpha_k-x}\geq \ceil{\frac{k}{2k+1}-1}\geq 0 $. Thus, we have
 \[
  \begin{aligned}
  a_k(u+1)+a_k(v)&=\ceil{\alpha_k(u)}+B=\ceil{\alpha_k(u-1)+\alpha_k}+B\\
 &=\ceil{A-x+\alpha_k}+B=A+B+\ceil{\alpha_k-x}\geq A+B.
 \end{aligned}
 \]
 Similarly, we obtain that $a_k(u)+a_k(v+1)\geq A+B.$ Hence the result holds.

 If $x<\alpha_k$, then  $0<\alpha_k-x\leq \frac{k}{2k+1}< 1$, and $\ceil{\alpha_k-x}=1 $.
 Therefore $a_k(u+1)=\ceil{A-x+\alpha_k}=A+\ceil{\alpha_k-x}=A+1.$
 If $y<\alpha_k$, then $a_k(v+1)=B+1$. In either of these cases one of
the two sums is $A+B+1$.
 On the other hand, $2\alpha_k-x-y<2\alpha_k<1$, and $\lceil 2\alpha_k-x-y\rceil\le 1$. Thus, the result holds.
\end{proof}

\begin{proposition}\label{prop:even-lower}
For $k,N\ge1$, let $M$ be a perfect matching of $\G_{2k,N}$. Then
\[
 f(\G_{2k,N},M)\ge a_k(N).
\]
\end{proposition}
\begin{proof}Suppose, for a contradiction, that a counterexample exists.
Among all counterexamples, choose one with the least height parameter $k$, and then,
among those with this $k$, choose one with the least width $N$.
The case $N=1$ is immediate since $a_k(1)=0$.

We first rule out even widths $N=2r\le2k$. For $1\le r\le k$, we have
\[
 r-1<\frac{k(2r-1)}{2k+1}<r,
 \qquad\text{so }a_k(2r)=r.
\]
If $r=k$, Proposition \ref{eq:square} gives this bound.
If $r<k$, then we transpose the rectangle and its perfect matching, writing the
transposed perfect matching as $M^{\mathsf T}$. Minimality of $k$ gives
\[
 f(\G_{2k,2r},M)=f(\G_{2r,2k},M^{\mathsf T})
 \ge a_r(2k)\ge r,
\]
where the last inequality follows from $2k-1\ge2r+1$.
Thus width of the counterexample is either odd or even with $N\ge2k+2$.

Suppose an internal column $c$, with $2\le c\le N-1$, is
matched entirely vertically. Both edge cuts adjacent to that column are
empty. Put $u=c-1$ and $v=N-c$. Then the two partitions at these edge cuts,
Lemma~\ref{lem:restriction}, and minimality of $N$ give
\[
 f(\G_{2k,N},M)\ge a_k(u)+a_k(v+1),\qquad
 f(\G_{2k,N},M)\ge a_k(u+1)+a_k(v).
\]
Lemma~\ref{lem:ceiling} contradicts the choice of $M$.
Consequently no internal column is matched entirely vertically.

Now split the rectangle at every empty cut. Then resulting rectangles
are $M$-saturated and have no empty internal edge cut. Thus a rectangle of width
one is a completely vertically matched column, and it can occur
only at the two ends. There are therefore at most two such rectangles.
Let $w_1,w_2, \ldots,w_t\ge2$ be the widths of the remaining rectangles.
Then $\sum^t_{i=1} w_i\ge N-2$.
Applying Lemma~\ref{lem:even-block} inside these disjoint rectangles, and by
 Lemma~\ref{lem:cycles}, we yields
\[
 f(\G_{2k,N},M)\ge\sum_{i=1}^{t}\ceil{\frac{w_i}{2}}\ge\ceil{\frac{\sum_{i=1}^{t}w_i}{2}}
 \ge\ceil{\frac{N-2}{2}}.
\]
If $N$ is odd, the last ceiling is $(N-1)/2$, an integer at least
$a_k(N)$ because $\alpha_k<1/2$. If $N$ is even, we have already
shown that $N\ge2k+2$, and
\[
 \frac{N-2}{2}-\frac{k(N-1)}{2k+1}
 =\frac{N-2k-2}{2(2k+1)}\ge0.
\]
Since $(N-2)/2$ is now an integer, this again yields
$f(\G_{2k,N},M)\ge a_k(N)$, which is a contradiction.
\end{proof}

\subsection{The lower bound for odd height}\label{sec:odd}

In this section we need the location information provided by Corollary~\ref{cor:certificate},
not merely its numerical conclusion.

\begin{lemma}\label{lem:odd-block}
Let $M$ be a perfect matching of $\G_{2k+1,2s}$, where $k,s\ge1$,
with no empty internal edge cut. Then $c(M)\ge s-1$.
\end{lemma}
\begin{proof}
Add a new row, numbered $2k+2$, below the rectangle, and match its vertices
horizontally across the edge cuts $C_1,C_3,\ldots,C_{2s-1}$. Denote the
resulting extended perfect matching by $M^+$. Apply the layered construction
to $M^+$, using the notation $\mathcal{A}_\ell$, $H_\ell$, $U_\ell$,
$n_\ell$, $c_\ell$ introduced above.

Since the added row is matched only across the odd edge cuts, it produces no
step at an even edge cut. Hence no $T_1$ interval there meets that row. Every
$R_1$ interval, by contrast, ends at an odd row, which is at most $2k+1$.
Therefore $U_1$, and along with it every higher layer, lies entirely in the
original rectangle.

Write $n_\ell^{\mathrm{e}}$ and $n_\ell^{\mathrm{o}}$ for the numbers of
intervals of $\mathcal{A}_\ell$ lying on even and on odd edge cuts,
respectively. Let $H_0^{\mathrm{e}}$ be the subgraph of $H_0$ induced by the
vertices at even edge cuts, and let $c_0^{\mathrm{e}}$ denote its number of
 components. Since every edge of $H_0$ joins two edge cuts of the
same parity, each component of $H_0^{\mathrm{e}}$ is also a component of
$H_0$. By the preceding paragraph, the supports of these components lie in
the original rectangle.

Retain the cycles $Z_{\ell,C}$ of Corollary~\ref{cor:certificate} such that
either $\ell\ge1$, or $\ell=0$ and $C$ is a component of
$H_0^{\mathrm{e}}$. Since
each $Z_{\ell,C}$ lies in its own component
shell $\G_{2k+1,2s}[S_{\ell,C}]$, distinct shells are pairwise disjoint, and every shell
involved lies in the original rectangle. Hence these cycles are pairwise disjoint
cycles inside the original rectangle, and they are $M$-alternating because
$M^+$ agrees with $M$ there.
 Therefore
\begin{equation}\label{eq:odd-parity-count}
 c(M)\ge c_0^{\mathrm e}+\sum_{\ell\ge1}c_\ell.
\end{equation}
The graph $H_0^{\mathrm e}$ has $n_0^{\mathrm e}$ vertices, and its
edges are precisely the $R_1$ intervals on odd cuts, so it has
$n_1^{\mathrm o}$ edges. The component inequality and the finite
telescoping sum give
\[
 c_0^{\mathrm e}\ge n_0^{\mathrm e}-n_1^{\mathrm o},
 \qquad
 \sum_{\ell\ge1}c_\ell
 \ge\sum_{\ell\ge1}(n_\ell-n_{\ell+1})=n_1.
\]
Substituting in \eqref{eq:odd-parity-count} yields
\[
 c(M)\ge n_0^{\mathrm e}-n_1^{\mathrm o}+n_1
 =n_0^{\mathrm e}+n_1^{\mathrm e}.
\]
Each of the $s-1$ even internal edge cuts $C_2,C_4,\ldots,C_{2s-2}$ is
nonempty. Its height function $h_j$ is nonconstant and starts and ends at zero,
so it has either a $T_1$ interval or an $R_1$ interval. Each such
edge cut therefore contributes at least one to the last sum, which
proves $c(M)\ge s-1$.
\end{proof}

\begin{proposition}\label{prop:odd-lower}
Let $M$ be a perfect matching of $\G_{2k+1,N}$, where $k\ge1$ and $N$
is positive and even. Then
\[
 f(\G_{2k+1,N},M)\ge \ceil{\frac{kN}{2k+2}}.
\]
\end{proposition}
\begin{proof}
First consider a rectangle  of width $2s$ with no empty internal edge cut.
If $s\le k$, then we transpose the rectangle and, applying
Proposition~\ref{prop:even-lower} with even height $2s$, and obtain that
\[
 f(\G_{2k+1,2s},M)
 \ge a_s(2k+1)=\ceil{\frac{2ks}{2s+1}}\ge s
 \ge\ceil{\frac{ks}{k+1}},
\]
where the middle inequality follows from
$2ks/(2s+1)\ge 2s^2/(2s+1)>s-1$.
If $s\ge k+1$, Lemmas~\ref{lem:cycles} and~\ref{lem:odd-block}
give $f(\G_{2k+1,2s},M)\ge c(M)\geq s-1$, and
\[
 s-1-\frac{ks}{k+1}=\frac{s-k-1}{k+1}\ge0.
\]
Since $s-1$ is an integer, in both cases we have proved
\begin{equation}\label{eq:odd-local}
 f(\G_{2k+1,2s},M)
 \ge\ceil{\frac{ks}{k+1}}.
\end{equation}

For an arbitrary perfect matching, an empty edge cut $C_j$ leaves a
perfect matching on its left $(2k+1)j$ vertices, so $j$ must be
even. Splitting at all empty edge cuts therefore gives saturated rectangles
of even widths $2s_1,\ldots,2s_t$, each with no empty internal edge cut.
Apply Lemma~\ref{lem:restriction} and \eqref{eq:odd-local} to obtain
\[
 f(\G_{2k+1,N},M)
 \ge\sum_{i=1}^{t}\ceil{\frac{ks_i}{k+1}}
 \ge\ceil{\frac{k\sum_{i=1}^t s_i}{k+1}}
 =\ceil{\frac{kN}{2k+2}}.
 \qedhere
\]
\end{proof}

\subsection{The upper bound}\label{sec:upper}

By Propositions \ref{prop:upper}, \ref{prop:even-lower}
and~\ref{prop:odd-lower}, we will complete the proof of Theorem~\ref{thm:main}.

\begin{proof} By Propositions~\ref{prop:even-lower} and~\ref{prop:odd-lower}, we obtain
the lower bounds of the minimum forcing numbers.
For $N\ge2k+1$, write $N=(2k+1)q+r$, with $q\ge1$ and
$0\le r\le2k$.

First we prove the rounding identity
\[
 \ceil{\frac{k(r-1)}{2k+1}}=\ceil{\frac{r-1}{2}}
 \qquad(0\le r\le2k)
\]
by distinguishing the two parities of $r$.
Let $r=2t$ with $0\le t\le k$. Then
\[
  \frac{k(r-1)}{2k+1}=\frac{k(2t-1)}{2k+1}
  =\frac{2kt-k}{2k+1}=t-\frac{t+k}{2k+1},
\]
and $0<\dfrac{t+k}{2k+1}\le\dfrac{2k}{2k+1}<1$. So
$t-1<t-\dfrac{t+k}{2k+1}<t$ and hence
$\left\lceil\dfrac{k(r-1)}{2k+1}\right\rceil=t$. Also we have
$\left\lceil\dfrac{r-1}{2}\right\rceil=\left\lceil t-\dfrac12\right\rceil=t$.
Let $r=2t+1$ with $0\le t\le k-1$. Then
\[
  \frac{k(r-1)}{2k+1}=\frac{2kt}{2k+1}=t-\frac{t}{2k+1},
\]
and $0\le\dfrac{t}{2k+1}<\dfrac{k}{2k+1}<1$. So
$\left\lceil\dfrac{k(r-1)}{2k+1}\right\rceil=t$, while
$\left\lceil\dfrac{r-1}{2}\right\rceil=\lceil t\rceil=t$.

Next, we prove the lower bound of Proposition \ref{prop:even-lower}
is the same as the upper bound of Proposition \ref{prop:upper}.
\[
  \begin{aligned}
 a_k(N)&=\ceil{\frac{k(N-1)}{2k+1}}=\ceil{\frac{k[(2k+1)q+r-1]}{2k+1}}=\ceil{kq+\frac{k(r-1)}{2k+1}}\\
 &=kq+\ceil{\frac{k(r-1)}{2k+1}}=kq+\ceil{\frac{r-1}{2}}.
   \end{aligned}
\]
The remaining case $N=2k$ is the square grid. By Proposition \ref{eq:square}, we have $$a_k(N)=\ceil{\frac{k(2k-1)}{2k+1}}=\ceil{k-\frac{2k}{2k+1}}=k.$$

For positive even $N\ge2k+2$, write $N=(2k+2)q+2r$, with
$q\ge1$ and $0\le r\le k$. Then the lower bound of Proposition \ref{prop:odd-lower}
\[
 \ceil{\frac{kN}{2k+2}}=\ceil{\frac{k[(2k+2)q+2r]}{2k+2}}=kq+\ceil{\frac{kr}{k+1}}=kq+\ceil{r-\frac{r}{k+1}}=kq+r,
\]
which is the upper bound in Proposition \eqref{eq:upper-odd}. This proves both equalities in Theorem \ref{thm:main}.
\end{proof}

\subsection*{Acknowledgment}
This work is supported by National Natural Science Foundation of China (Grant No. 12271229), Natural Science Foundation of Inner Mongolia Autonomous Region (Grant No. 2025QN01008), and first-class discipline research special project (Grant No. YLXKZX-NGD-055).

\end{document}